\documentclass[10pt,a4paper]{amsart}
\usepackage{graphicx, amssymb, xcolor,pdfsync}
\usepackage[all,cmtip]{xy}
\numberwithin{equation}{section}
\usepackage{mathrsfs}
\usepackage{tikz}
\usepackage{tikz-cd}
\usepackage{faktor}
\usepackage{setspace}
\usepackage{dsfont}
\usepackage{hyperref}
\usepackage{graphicx}% http://ctan.o rg/pkg/graphicx
\usepackage{yhmath}% http://ctan.org/pkg/yhmath
\usepackage{mathdots}% http://ctan.org/pkg/mathdots
\usepackage{MnSymbol}% http://ctan.org/pkg/mnsymbol

\hypersetup{
    colorlinks=true,       % false: boxed links; true: colored links
    linkcolor=blue,          % color of internal links
    citecolor=blue,        % color of links to bibliography
    filecolor=blue,      % color of file links
    urlcolor=blue           % color of external links
}
\usepackage{tikz}
\usetikzlibrary{matrix,arrows}

\usepackage[switch]{lineno}
\usepackage{yfonts}
\advance\hoffset by -0.9 truecm

\begin{document}
\newcommand{\lcm}{\mbox{lcm}}
\newcommand{\s}{\vspace{0.2cm}}
\newcommand{\Sp}{\mbox{Sp}}
\newcommand{\sy}{\mbox{sym}}
\newcommand{\GP}{\mathcal{G}_p}
\newcommand{\FP}{\mathcal{F}_p}
\newcommand{\G}{\mathbb{Z}_p^2 \rtimes \mathbf{D}_3}
\newcommand{\Z}{\mathbb{Z}}
\newcommand{\D}{\mathbf{D}}
\newcommand{\Q}{\mathcal{Q}}
\newcommand{\HH}{\mathds{H}}
\newcommand{\oph}{orientation-preserving homeomorphism}
\newcommand{\scc}{symmetric crosscap number }

\newtheorem{theo}{Theorem}
\newtheorem{prop}{Proposition}
\newtheorem{coro}{Corollary}
\newtheorem{lemm}{Lemma}
\newtheorem{claim}{Claim}
\newtheorem{conj}{Conjecture}
\newtheorem{example}{Example}
\theoremstyle{remark}
\newtheorem{rema}{\bf Remark}
\newtheorem*{rema1}{\bf Remark}
\newtheorem*{defi}{\bf Definition}
\newtheorem*{theo*}{\bf Theorem}
\newtheorem*{coro*}{Corollary}
\newtheorem*{conj*}{Conjecture}
\newtheorem*{theoA}{\bf Theorem A}
\newtheorem*{theoB}{\bf Theorem B}
\newtheorem*{theoC}{\bf Theorem C}
\newtheorem*{theoD}{\bf Theorem D}
\newtheorem*{coroA1}{\bf Corollary A1}
\newtheorem*{coroA2}{\bf Corollary A2}
\newtheorem*{coroB1}{\bf Corollary B1}
\newtheorem*{coroB2}{\bf Corollary B2}
\newtheorem*{coroC1}{\bf Corollary C1}
\newtheorem*{coroC2}{\bf Corollary C2}
\newtheorem*{coroD1}{\bf Corollary D1}
\newtheorem*{coroD2}{\bf Corollary D2}

\title{The symmetric crosscap number of two series of groups}
\date{}

\author{Sebasti\'an Reyes-Carocca and Agust\'in Suazo}
\address{Departamento de Matem\'aticas, Facultad de Ciencias, Universidad de Chile, Las Palmeras 3425, Santiago, Chile}
\email{sebastianreyes.c@uchile.cl, agustin.suazo@ug.uchile.cl}

\thanks{Partially supported by ANID Fondecyt Regular Grants 1260144 and 1230708}

\begin{abstract} 
The \scc of a finite group $G$ is the smallest integer $g$ for which there exists an unbordered non-orientable Klein surface (equivalently, a real algebraic curve without $\mathbb{R}$-rational points) of topological genus $g$ endowed with a $G$-action. In this note we determine the \scc for the group families $C_n \times \D_l \times \D_m$ and $\D_n \times \D_l \times \D_m$ where $n, l, m \geqslant 2$ are integers. These results extend earlier work by Etayo and Mart\'inez, and contribute to the determination of the \scc of finite groups.
\end{abstract}
\maketitle
\thispagestyle{empty}

\section{Introduction and statement of the result}
The study of the groups of automorphisms of algebraic curves has attracted considerable interest for decades, although several key problems still remain unsolved. It is a classical result that the category of compact Riemann surfaces is equivalent to that of complex projective algebraic curves, and therefore the study of these objects relates several areas, including complex, algebraic, hyperbolic and projective geometry, combinatorics, complex analysis and number theory.  

\s

Klein surfaces are a natural generalisation of compact Riemann surfaces, as their complex structures allow analytic and antianalytic transition functions instead of analytic transition functions only. Analogously to the case of Riemann surfaces, a functional equivalence holds between Klein surfaces and real algebraic curves. Even though the study of Klein surfaces goes back to the foundational work of Klein himself, these objects continue to be part of an active and vibrant area of research.  For a comprehensive and up-to-date overview of the area, we refer the reader to the recent survey \cite{BuCi21} and the references therein.

\s

Klein surfaces can be orientable or non-orientable, and  also can have non-empty boundary. Whereas compact Riemann surfaces are classified up to homeomorphisms by their genus only, for Klein surfaces the topological classification involves a triple $(g,k,\epsilon)$, where $g$ is the topological genus, $k$ is the number of boundary components, and $\epsilon=2$ if the surface is orientable and $\epsilon=1$ otherwise. The  algebraic genus of the surface is $p=\epsilon g +k-1.$

\s

Two classical results in the theory of Riemann surfaces, due to Schwarz and Hurwitz, are the finiteness of the  full conformal automorphism group of a Riemann surface of genus $g \geqslant 2$, and the fact that its order is bounded by $84(g-1)$. The analogous result for Klein surfaces was proved by Singerman in \cite{singerman71g}. More precisely, the automorphism group of a Klein surface of algebraic genus $p\geqslant 2$ is finite, and  its order is bounded by $84(p-1)$. Shortly thereafter, May refined this bound to $12(p-1)$ for the class of Klein surfaces with non-empty boundary, and showed that this maximum is attained for infinitely many values of $p.$ See \cite{May75} and \cite{May77}.

\s
Another important result in the area, proved by Greenberg in \cite{Gre}, states that every finite group acts on some compact Riemann surface. Later, Bujalance in \cite{notaemilio} extended this result for Klein surfaces. Indeed, each finite group can be realised as a group of automorphisms of an orientable or non-orientable Klein surface, both with and without boundary; see \cite[Theorem 3.2]{BuCi21} (and also \cite[Theorem A]{May01}). Ever since these results were established, the study of groups of automorphisms of Klein surfaces has garnered significant attention.

\s

 In this paper, we focus on unbordered non-orientable Klein surfaces and on their automorphisms; they correspond to real algebraic curves possessing no $\mathbb{R}$-rational points. The automorphism groups of these surfaces are known in low genera. By employing tools coming from graph theory, the cases $g=1$ and $g=2$ were studied by Tucker in \cite{Tucker}.  Later, Bujalance, Etayo and Mart\'inez in \cite{B345} addressed the cases $3,4$ and $5,$ and more recently Bacelo extended the classification up to genus 8 in \cite{Ba1}, \cite{Ba2} and \cite{Ba3}.

\s

 An interesting problem in this context is the one of considering all group actions on unbordered non-orientable Klein surfaces of a fixed group, and then determine the smallest topological genus of these surfaces. Let $\mathscr{M}_{g, 0,-}$ denote the moduli space of isomorphism classes of unbordered non-orientable Klein surfaces of topological genus $g >0$ and 
let $G$ be a fixed abstract finite group. The {\it symmetric crosscap number} of $G$ is the integer defined as $$\tilde{\sigma}(G)=\min_{g >0}\{G \mbox{ acts on some } X \in \mathscr{M}_{g, 0,-}\}.$$
By employing this terminology, we can state the following two natural problems.
\s

{\bf P1.} Determine all groups $G$ satisfying $\tilde{\sigma}(G) = c$ for a fixed positive integer $c$.

{\bf P2.} Compute the value of $\tilde{\sigma}(G)$ for a given finite abstract group $G$.

\s

Both problems have recently been investigated. We briefly review the state of the art.  According to \cite{Tucker}, there are precisely three groups and two series of groups with \scc equal to 1, and two series of groups with \scc equal to 2. For $c >2$ there are only finitely many groups with  symmetric crosscap number $c$. As shown in \cite{May01}, there is no group with \scc equal to 3 (it remains an open problem whether another integer enjoys this property). Besides, as proved in \cite{B345}, there are only two and nine groups with \scc equal to 4 and 5 respectively. The complete list of groups whose \scc is at most 17 was obtained in \cite{Ba17}. We refer to \cite{conderpage} for the list of groups with \scc up to 32, obtained via computer-aided methods.

\s

Concerning the second problem, the \scc of groups of order less than 127 is known  (see \cite{Ba63},  \cite{conderpage} and \cite{EE13}). The case of cyclic groups was investigated in \cite{B83c}, and this work was subsequently extended to abelian groups in \cite{GroA}. The \scc is also known for some families of groups. For instance, dicyclic groups and Hamiltonian groups with no odd-order part were studied in \cite{May01}, whereas direct products of a cyclic group with either the dicyclic group of order $12$ or the tetrahedral group $\mathbf{A}_4$ were considered in \cite{EE12}.  Quasi-abelian and generalised quasi-dihedral groups were considered recently in \cite{QH} and \cite{QH2}. In addition, Etayo and Mart\'inez in \cite{EM1} determined the \scc of  direct products of a cyclic group and a dihedral group. Later, this work was extended by the same authors in \cite{EM2} to the case of the direct product of two dihedral groups. See also \cite{EMC}.

\s

In this short note, we build upon the works discussed above and generalise the results of Etayo and Mart\'inez to a broader setting, involving direct products of three factors instead of two. We denote by $C_n$ and $\D_n$ the cyclic and dihedral group of order $n$ and $2n$ respectively. The symbol $\lcm(n,m)$ denotes the least common multiple of $n$ and $m.$ The main result of this article is the following.

\s

{\bf Theorem.} Let $m, l, n \geqslant 2$ be integers, and write $M=\min\{\mbox{lcm}(n,l),\mbox{lcm}(n,m),\mbox{lcm}(l,m)\}$.

\s

The symmetric crosscap number of $C_n \times \D_l \times \D_m$ is given as follows. If $n \neq 2$ then

\begin{displaymath}\tilde{\sigma}(C_n \times \D_l \times \D_m)=
\left\{ \begin{array}{ll}
2+4nlm(\frac{1}{2}-\frac{1}{2M}) & \textrm{if $n,l,m$ are odd,}\\
 2+4nlm & \textrm{if $n,l,m$  are even,}\\
 2+3nlm & \textrm{if exactly two among  $n,l,m$ are even,}\\
2+2nlm & \textrm{if exactly one among $n,l,m$ is even.}
  \end{array} \right.
\end{displaymath}

If $n=2$ then 
\begin{displaymath}\tilde{\sigma}(C_2 \times \D_l \times \D_m)=
\left\{ \begin{array}{ll}
2+4lm & \textrm{if $l,m$ are even,}\\
2+2lm & \textrm{if exactly one among $l,m$ is even,}\\
2+2l(m-1) & \textrm{if $l \geqslant m$ are odd.}
\end{array} \right.
\end{displaymath}

\s

The symmetric crosscap number of $\D_n \times \D_l \times \D_m$ is given as follows.

\begin{displaymath}\tilde{\sigma}(\D_n \times \D_l \times \D_m)=
\left\{ \begin{array}{ll}
2+4nlm(\frac{1}{2}-\frac{1}{2M}) & \textrm{if $n,l,m$ are odd,}\\
2+6nlm & \textrm{if $n,l,m$ are even,}\\
2+4nlm & \textrm{if exactly two among $n,l,m$ are even,}\\
2+2nlm & \textrm{if exactly one among $n,l,m$ is even.}\\

\end{array} \right.
\end{displaymath}

\s

The article is organised as follows. In \S\ref{preli} we shall  introduce some notation and briefly review the basic preliminaries concerning Klein surfaces, NEC groups and group actions. The proof of the main result for odd parameters is given in \S\ref{sodd}. After an interlude on reduced areas and abelian groups in \S\ref{inter}, we prove the main result when at least one parameter is even in \S\ref{seven}.

\subsection*{Acknowledgments} The authors are grateful to Professor Jos\'e Javier Etayo (Universidad Complutense de Madrid), who generously pointed out a mistake in an earlier version of this paper. 

\section{Preliminaries}\label{preli}

Klein surfaces are  compact connected surfaces endowed with a dianalytic structure. Although the origins  of these surfaces can be tracked back to Klein himself, they were formally introduced more recently by Alling and Greenleaf in \cite{AG}. We refer the reader to  \cite{Blibro} and \cite{N90} for a modern treatment of these objects. 

\s

We denote by $\mbox{Aut}^{\pm}(\mathds{H})$ the group of conformal and anticonformal automorphisms of the upper half-plane $\mathds{H}$. This group is endowed with a canonical topology obtained from its identification with the $2 \times 2$ real projective general linear group. A  non-Euclidean crystallographic group (a NEC group, for short)  is a discrete subgroup $\Gamma$ of $\mbox{Aut}^{\pm}(\mathds{H})$ such that $\mathds{H}/\Gamma$ is compact. 

\s

Following Macbeath  \cite{McB67}, the signature of a NEC group $\Gamma$ is a tuple of integers and symbols of the form \begin{equation}\label{signec}\sigma(\Gamma)=(g; \pm, [m_1, \ldots, m_r], \{(n_{1,1}, \ldots, n_{1,s_1}), \ldots, (n_{k,1}, \ldots, n_{k,s_k})\})\end{equation}where $g, r, k, s_i \geqslant 0$ and $m_i, n_{i,j} \geqslant 2$. The integers $m_i$ and $n_{i,j}$ are the proper periods and the link-periods respectively, and the tuples $(n_{i,1}, \ldots, n_{i, s_i})$ are the period-cycles. If $\Gamma$ is a NEC group with  signature \eqref{signec} then  $\Gamma$ has a  canonical presentation in terms of the following generators: 
\begin{enumerate}
\item elliptic transformations $x_l$ for $1 \leqslant l \leqslant r,$ 
\item reflections $c_{i,j}$ for $1 \leqslant i \leqslant k$ and $0 \leqslant j \leqslant s_i,$
\item orientation-preserving transformations $e_i$ for $1 \leqslant i \leqslant k,$ and
\item either hyperbolic transformations $a_t, b_t$ for $1 \leqslant t \leqslant g,$ or glide reflections $d_t$ for $1 \leqslant t \leqslant g.$
\end{enumerate}The relations  depend on the symbol $\pm.$ If this symbol is $+$ then the relations are given by$$ x_1^{m_1}=\cdots=x_r^{m_r}=c_{i,j-1}^2=c_{i,j}^2=(c_{i,j-1}c_{i,j})^{n_{i,j}}=e_i^{-1}c_{i,0}e_ic_{i,s_i}= \Pi_{l=1}^r
x_l \Pi_{i=1}^ke_i\Pi_{t=1}^g[a_t,b_t]=1,$$where $[u,v]=uvu^{-1}v^{-1}$. Similarly, in the other case the relations are given by $$ x_1^{m_1}=\cdots=x_r^{m_r}=c_{i,j-1}^2=c_{i,j}^2=(c_{i,j-1}c_{i,j})^{n_{i,j}}=e_i^{-1}c_{i,0}e_ic_{i,s_i}= \Pi_{l=1}^r
x_l \Pi_{i=1}^ke_i\Pi_{t=1}^gd_t^2=1.$$From now on,  any NEC group of signature \eqref{signec} will be assumed to be presented as above.  The reduced hyperbolic area of a fundamental region of a NEC group $\Gamma$ of signature \eqref{signec}  is 
 $$\mu(\Gamma)=\epsilon g+k-2+\Sigma_{l=1}^r(1-\tfrac{1}{m_l})+\tfrac{1}{2} \Sigma_{i=1}^k\Sigma_{j=1}^{s_i}(1-\tfrac{1}{n_{i,j}})$$where $\epsilon=2$ if the sign is $+$  and $\epsilon=1$ otherwise. The number above is called the reduced area of the NEC group $\Gamma$ and also the reduced area of the signature $s(\Gamma).$

\s
 
Klein surfaces and NEC groups are intimately related by the  uniformisation theorem. Let $X$ be a Klein surface
of algebraic genus $p \geqslant 2$ with topological data $(g,k,\epsilon)$. The uniformisation theorem \cite{uni} establishes that there is a  NEC group $\Gamma$ such that $X \cong \mathds{H}/\Gamma$ and the signature of $\Gamma$ is $(g; \pm, [-], \{(-), \stackrel{k}{\ldots}, (-)\}),$ where the sign is $+$ if and only if $\epsilon=2.$ See also \cite[Theorem 1.2.3]{Blibro}.  We say that a NEC group as before is a surface NEC group. Observe that the uniformisation theorem excludes seven cases only: the real projective plane, the M\"{o}bius strip and the Klein bottle in the non-orientable case, and the sphere, the tori, the closed disks and the closed annuli in the orientable case.

\s

 The combinatorial theory of NEC groups permits to describe  groups actions on Klein surfaces, as follows. A finite abstract group ${G}$ acts on the Klein surface $X \cong \mathds{H}/\Gamma$ if and only if there is a NEC group $\Lambda$ and a group epimorphism (surface-kernel epimorphism or ske for short) $$\Theta: \Lambda \to G \mbox{ such that } \mbox{ker}(\Theta)=\Gamma.$$The quotients $X/G$ and $\mathds{H}/\Lambda$ are isomorphic as orbifolds and the data associated to the action is encoded in $\Theta$. We say that ${G}$ acts on $X$ with signature $\sigma(\Lambda)$ and that the action is represented by $\Theta$. In addition, the well known Riemann-Hurwitz formula in this case reads $\mu(\Gamma)=p-1=|G|\mu(\Lambda)$ where $p$ is  the algebraic genus of $X$. 

\s

If $\Gamma$ is a NEC group then its canonical Fuchsian subgroup is the subgroup $\Gamma^+$ formed by the orientation-preserving elements of $\Gamma$. If $\Gamma \neq \Gamma^+$ then $\Gamma$ is called proper. In such a case, according to  \cite{singerman74}, the algebraic genus of $X \cong \mathds{H}/\Gamma$ agrees with the topological genus of the orientable double cover $\mathds{H}/\Gamma^+$ of $X.$  In addition, the signature of $\Gamma^+$ is explicitly determined from the one of $\Gamma$. Let $X$ be a Klein surface of algebraic genus $p\geqslant 2$ and let $G$ be a finite group. Assume that $G$ acts on $X$ and that the action is represented by ske $\Theta: \Lambda \to G.$  We recall two known facts proved by Singerman in \cite{singerman71g} and Bujalance in \cite{B83c}.

\begin{enumerate}
\item[(1)] $X$ is non-orientable if and only if $\Theta(\Lambda^{+}) = G$.

\item[(2)]  $X$ is unbordered if and only if $\Theta$ preserves the order of the elements $x_i, c_i$ and $c_{i,j-1}c_{i,j}$
\end{enumerate}

If a ske satisfies the two properties above then we say that $\Theta$ is a  unbordered non-orientable surface-kernel epimorphism; hereafter, referred to as \textit{u-ske} for short.

\subsection*{Notation} For integers $n,l,m \geqslant 2$ we denote by $\mathscr{G}$ the direct product $C_n \times \D_l \times \D_m$. This group will be always assumed to be presented by generators  $X, A, B, C, D$ where  $$C_n=\langle X \,|\, X^n=1\rangle, \, \D_l=\langle A, B \,|\, A^2=B^2=(AB)^l=1\rangle \, \mbox{ and } \,\D_m=\langle C, D \,|\, C^2=D^2=(CD)^m=1\rangle.$$Similarly, we denote by $\mathscr{H}$ the group $\D_n \times \D_l \times \D_m$ and this will be assumed to be presented by generators  $E, F, A, B, C, D$ where $A, B, C, D$ satisfy the relations above, and  $\D_n=\langle E, F \,|\, E^2=F^2=(EF)^n=1\rangle.$

\begin{rema1}
We recall here a very simple fact that will be used repeatedly along the article. Each set of generators of $\mathscr{G}$ must contain at least two elements of even order that are $\langle X, AB, CD\rangle$-inequivalent.
\end{rema1}

\section{The case of odd parameters}\label{sodd}
 Throughout this section we assume that $n,l,m\geqslant 3$ are odd integers.

\begin{lemm}\label{existe} There is an unbordered non-orientable Klein surface of topological genus $$2+4nlm(\tfrac{1}{2}-\tfrac{1}{2M}) \mbox{ where } M=\min\{\lcm(n,l),\lcm(n,m), \lcm(l,m)\},$$ endowed with a group of automorphisms isomorphic to $\mathscr{G}$.
\end{lemm}
\begin{proof} Assume 
 $M=\lcm(n,m)$ and let \begin{equation*}
   \Lambda= \langle x_1, x_2, e_1, c_{1,0} : x_1^2= x_2^{2M}=c_{1,0}^2= [e_1,c_{1,0}]= x_1x_2e_1=1\rangle.\end{equation*}be a NEC group of signature $\sigma=(0;+,[2,2M],\{(-)\})$. 
Consider the group homomorphism $\Theta:\Lambda \to \mathscr{G}$ given by \begin{equation}\label{hola}
        \Theta(x_1,x_2,e_1,c_{1,0})=((CD)CB, X(CD)A, X^{-1}(AB)C, C).
    \end{equation}Observe that every finite order generator of   $\Lambda$ is sent by $\Theta$ to an element of the same order and therefore $\Gamma:=\mbox{ker}(\Theta)$ does not contain elements of finite order. Furthermore, the equality
    \begin{equation*}
       (X, A, B,  D)= \Theta((x_2c_{1,0})^{n+1}, x_2^M, (x_1c_{1,0})^m,  c_{1,0}x_1(x_1c_{1,0})^mc_{1,0}).
    \end{equation*}shows that $\Theta$ is surjective. If  $t=\lcm(n,l)$ then $e_1^{t}c_{1,0}$ is a orientation-reversing element of $\Lambda$ that belongs to $\Gamma$ and therefore $\Theta$ is an u-ske. Thus $X := \mathds{H}/\Gamma$ is an unbordered non-orientable Klein surface endowed with an action of  $\mathscr{G}$ with signature $\sigma$. The Riemann-Hurwitz formula reads $$g-2=4nlm \cdot \mu(\Lambda) \mbox{ where }\mu(\Lambda)=\tfrac{1}{2}-\tfrac{1}{2M},$$and $g$ is the topological genus of $X.$ Thus, the topological genus of $X$ is the desired value and the proof follows. Observe that the case $M = \lcm(n, l)$ is  analogous and follows by interchanging $A$ and $B$ with $C$ and $D$ in \eqref{hola}. We now assume $M=\lcm(l,m)$ and consider  a NEC group $\Lambda$ of signature $(0;+,[-],\{(-),(M)\})$ canonically presented 
      \begin{equation*}
        \langle e_1, e_2, c_{1,0},c_{2,0},c_{2,1} :  c_{1,0}^2= c_{2,0}^2= c_{2,1}^2=(c_{2,0}c_{2,1})^M= [e_1,c_{1,0}]=e_2^{-1}c_{2,0}e_2c_{2,1}= e_1e_2=1\rangle.
    \end{equation*}Then, by proceeding as in the previous case, one sees that the map 
  $\Theta:\Lambda \to \mathscr{G}$ given by  \begin{equation*}
\Theta(e_1,e_2,c_{1,0},c_{2,0},c_{2,1})=(X^{-1}(AB)A(DC), X(AB)A(CD), (AB)A, AC, (AB)^2A(CD)^{-2}C).
    \end{equation*}is an u-ske (note that $e_{2}^{nm}c_{1,0} \in \mbox{ker}(\Theta)$), and the proof of the lemma is done.
    \end{proof}

 In what follows we will show that there is no action of $\mathscr{G}$ on an unbordered non-orientable Klein surface of topological genus smaller than $2+4nlm(\frac{1}{2}-\frac{1}{2M})$. To accomplish this task we proceed by contradiction:  assume that such an action exists.  Then its signature $\sigma$ must have reduced area smaller than $\frac{1}{2}-\frac{1}{2M}$ and, in addition, the corresponding NEC must contain orientation-reversing elements and  cannot be generated by involutions only. Etayo and Mart\'inez in \cite[\S 2]{EM2} obtained 
 the list of signatures satisfying the aforementioned properties. After considering this list, we see that $\sigma$ must be one of following possibilities:

\s

\begin{center}
\begin{tabular}{llll}
$\sigma_1=(0;+,[\alpha, \beta],\{(-)\})$ & $\sigma_2=(0;+,[\alpha],\{(\beta,\gamma)\})$ & $\sigma_3=(0;+,[-],\{(\alpha),(-)\})$ & $\sigma_4=(0;+,[3],\{(2,2,2)\})$ \\
$\sigma_5=(0;+,[2,3],\{(2)\})$ & $\sigma_6=(0;+,[\alpha],\{(\beta)\})$ & $\sigma_7=(1;-,[-],\{(\alpha)\})$ & \,
\end{tabular}
\end{center}

\s

We proceed to study these seven signatures separately. In each case we assume  that $\mathscr{G}$ acts on an unbordered non-orientable Klein surface of topological genus smaller than $2+4nlm(\frac{1}{2}-\frac{1}{2M})$ with the corresponding signature, and that the action is represented by the u-ske $\Theta$. 

\subsection*{The signature $\sigma_1=(0;+,[\alpha,\beta],\{(-)\})$} Consider a NEC group $\Lambda_1$ of signature $\sigma_1$ given by \begin{equation*}
   \Lambda_1= \langle x_1, x_2, e_1,c_{1,0} : x_1^\alpha= x_2^\beta= c_{1,0}^2= [e_1,c_{1,0}]=x_1x_2e_1=1\rangle \mbox{ where } \alpha, \beta >1.
\end{equation*}Observe that the reduced area $\mu(\Lambda_1)$ of $\Lambda_1$ is $1-\tfrac{1}{\alpha}-\tfrac{1}{\beta}.$
 Without loss of generality, we can assume $\alpha \leqslant \beta$ and consequently the fact that  $0<\mu(\Lambda_1)<\frac{1}{2}$ implies that $$(\alpha, \beta) \in \{(3,3), (3,4), (3,5)\}\mbox{ or } \alpha=2 \mbox{ and } \beta >2.$$The signature of $\Lambda_1^+$ is $(0;\alpha,\beta,\beta,\alpha)$ with  canonical presentation   $\langle x_1,x_2,c_{1,0}x_2^{-1}c_{1,0},c_{1,0}x_1^{-1}c_{1,0}\rangle.$
\begin{lemm}
 $\alpha$ and $\beta$ are even, and not divisible by $4.$ 
\end{lemm}
\begin{proof} The second statement follows directly from the fact that $\mathscr{G}$ does not have elements of order 4. Since $\Theta(\Lambda_1^+)=\mathscr{G}$ we have that $\mathscr{G}=\langle \Theta(x_1),\Theta(x_2),\Theta(c_{1,0}x_2^{-1}c_{1,0})\rangle$. If $\beta$ were odd then $\mathscr{G}$ would be generated by three elements, two of which have odd order. This contradicts the fact that each generating set of $\mathscr{G}$ must contain at least two elements of even order. The case $\alpha$ odd is analogous. 
\end{proof}

The lemma above says that $\sigma_1=(0;+,[2,2\hat{\beta}],\{(-)\})$ for some $\hat{\beta}>1$ odd. For each $g \in \mathscr{G}$ we denote by $[g]$ its class  in the quotient group $\mathscr{G}/\langle X, AB, CD\rangle \cong C_2^2.$

\begin{lemm} \label{l3}
$\Theta(x_2)$ is equal to $X^i(AB)^t(CD)^sC$ or $X^i(AB)^kA(CD)^u$ for some integers $i,t,s,k,u$.
\end{lemm}

\begin{proof}
We proceed by contradiction and assume that $\Theta(x_2)=X^i(AB)^kA(CD)^sC$ for some integers $i,k,s.$ The fact that $\Theta(\Lambda_1^+)=\mathscr{G}$ implies that $
C_2^2\cong\langle[\Theta(x_1)],[\Theta(x_2)],[\Theta(c_{1,0}x_2c_{1,0})]\rangle=\langle[\Theta(x_1)],[AC]\rangle,$ showing that $[\Theta(x_1)]$ is equal to $[A]$ or $[C]$. Thus $\Theta(x_1)$ is equal to  $(AB)^{k'}A$ or $(CD)^{s'}C$ for some integers $k',s'$. Without loss of generality, we can assume that the former possibility holds and therefore $\Theta(x_1x_2)=X^i(AB)^{k'-k}(CD)^sC$. The relation $[e_1,c_{1,0}]=1$ shows that $\Theta(c_{1,0})$ is an involution that commutes with $X^i(AB)^{k'-k}(CD)^sC.$ If $k \neq k'$ then necessarily $\Theta(c_{1,0})=(CD)^sC$ and therefore $\Theta(c_{1,0}x_2c_{1,0})=\Theta(x_2).$ It follows that $$\mathscr{G}=\langle\Theta(x_1),\Theta(x_2),\Theta(c_{1,0}x_2c_{1,0})\rangle=\langle(AB)^{k'}A,X^i(AB)^kA(CD)^sC\rangle$$and thereby $\mathscr{G}/\langle X, A, B\rangle \cong \langle (CD)^sC\rangle$, which is a contradiction. The case $k = k'$ is analogous.
\end{proof}

We denote by $\pi_1, \pi_2$ and $\pi_3$ the canonical projections from $\mathscr{G}$ onto $C_n=\langle X\rangle, \D_l =\langle A, B \rangle$ and $\D_m=\langle C, D\rangle$ respectively. The composite surjective map $\pi_i\circ \Theta$ is denoted by $\Theta_i$ for $i=1,2,3.$
\begin{lemm}\label{l4}
     $\Theta(x_1)=(AB)^{k'}A(CD)^{s'}C$ for some $k'$ and $s'.$
\end{lemm}

\begin{proof}
    Assume that $\Theta(x_1)=(AB)^{k'}A$ for some $k'$. Observe that  $\Theta_3(\Lambda_1^+)=\D_m$ and  $\Theta_3(x_1)=\Theta_3(c_{1,0}x_1c_{1,0})=1$. The fact that $\mathscr{G}=\langle \Theta(x_1),\Theta(x_2), \Theta(c_{1,0}x_1c_{1,0})\rangle$ implies that $\D_m \cong \mathscr{G}/\langle X, A, B \rangle \cong \langle \Theta_3(x_2)\rangle$ which is impossible. The case  $\Theta(x_1)=(CD)^{s'}C$ is ruled out analogously.\end{proof}

\begin{lemm}
    $\hat{\beta}$ is equal to $\lcm(n,l)$ or $\lcm(n,m)$.
\end{lemm}

\begin{proof} By Lemma \ref{l3} we have two possibilities for $\Theta(x_2).$ We first assume the former one, that is, $\Theta(x_2)=X^i(AB)^t(CD)^sC$. Since $x_1$ and $c_{1,0}$ are involutions, we have that $\Theta_1(x_1)=\Theta_1(c_{1,0})=1.$ Now, the fact that $\mathscr{G}=\langle\Theta(x_1), \Theta(x_2), \Theta(c_{1,0})\rangle$ implies that $C_n=\langle\Theta_1(x_2)= X^i\rangle$, showing that $X^i$ has order $n$. 
Besides, by Lemma \ref{l4}, we have that $\Theta_2(x_1)=(AB)^kA$ for some $k.$  Observe that the relation $[x_1x_2, c_{1,0}]=1$ implies that $\Theta_2(x_1x_2)=(AB)^{k-t}A$ and $\Theta_2(c_{1,0})$ commutes. This
forces that $\Theta_2(c_{1,0})$ is equal to either $(AB)^{k-t}A$ or  the identity. In any case, we obtain that  $\D_l=\langle\Theta_2(x_1),\Theta_2(x_2), \Theta_2(c_{1,0})\rangle=\langle(AB)^kA, (AB)^t\rangle$ and therefore  $(AB)^t$ has order $l.$ We then conclude that $\Theta(x_2)$ has order $2\lcm(n,l)$, showing that $\hat{\beta}=\lcm(n,l)$ as desired. If we assume  $\Theta(x_2)=X^i(AB)^kA(CD)^u$ then we proceed analogously to obtain that $\hat{\beta}=\lcm(n,m)$.
\end{proof}

As a result of the preceding lemmata, we obtain the following result.

\begin{prop}
   If $\mathscr{G}$ acts on $S$ with signature $\sigma_1$ then the topological genus $g$ of $S$ satisfies
    \begin{equation*}
        g\geqslant 2+4nlm(\tfrac{1}{2}-\tfrac{1}{2N})
  \mbox{ where } N=\min\{\lcm(n,l), \lcm(n,m)\}.  \end{equation*}
\end{prop}

\subsection*{The signature $\sigma_2=(0;+,[\alpha],\{(\beta,\gamma)\})$.} Consider a NEC group $\Lambda_2$ of signature $\sigma_2$ given by
\begin{equation*}
    \langle x_1, e_1,c_{1,0},c_{1,1},c_{1,2} : x_1^{\alpha}= c_{1,0}^2=c_{1,1}^2=c_{1,2}^2= (c_{1,0}c_{1,1})^{\beta}=(c_{1,1}c_{1,2})^{\gamma}= e_1^{-1}c_{1,0}e_1c_{1,2}=  x_1e_1=1\rangle
\end{equation*}where $\alpha, \beta, \gamma>1$ are integers. The reduced area of $\Lambda_2$ is $1-\frac{1}{\alpha}-\frac{1}{2\beta}-\frac{1}{2\gamma}.$ The signature of $\Lambda_2^+$ is $(0;\alpha, \alpha, \beta, \gamma)$ and a canonical presentation for it is $
\Lambda_2^+=\langle x_1,c_{1,0}x_1^{-1}c_{1,0}, c_{1,0}c_{1,1},c_{1,1}c_{1,2}\rangle.$

\begin{lemm}
$\beta=\gamma=2$  and $\alpha >2$ is even and not divisible by 4
\end{lemm}

\begin{proof}
It is clear that none of the parameters is divisible by 4. If $\alpha=2$ then $\mathscr{G}$ is generated by involutions only, which is not possible. If $\alpha$ were odd then the fact that $\Theta(\Lambda_2^+)=\mathscr{G}$ would imply that $\mathscr{G}$ is generated by three elements, two of them of odd order, and this is not possible either.  If $\beta$ and $\gamma$ were odd then the fact that $\mathscr{G}=\langle \Theta(c_{1,0}x_1^{-1}c_{1,0}), \Theta(c_{1,0}c_{1,1}),\Theta(c_{1,1}c_{1,2})\rangle$ would imply that $\mathscr{G}$ can be generated by three elements, two of which have odd order; a contradiction. Thus, without loss of generality, we have that $\beta$ is even. The fact that the product of two involutions of $\mathscr{G}$ has order even if and only if they are non-conjugate shows that $\Theta(c_{1,0})$ and $\Theta(c_{1,1})$ are non-conjugate. In turn, as $\Theta(c_{1,0})$ is conjugate to $\Theta(c_{1,2}),$ the same argument allows us to conclude that the order $\gamma$ of the product $\Theta(c_{1,1})\Theta(c_{1,2})$ is even. Now, if we assume that $\beta \neq 2$ then $\alpha, \beta \geqslant 6$ and $\gamma \geqslant 2$ and therefore the reduced area of $\Lambda_2$ is greater than or equal to $\tfrac{1}{2}$, contradicting our assumption.
\end{proof}

By the lemma above, we have that $\sigma_2=(0;+,[2\hat{\alpha}],\{(2,2)\})$ where $\hat{\alpha}>1$ is odd. As before, for each $g \in \mathscr{G}$ we denote by $[g]$ its class  in the quotient group $\mathscr{G}/\langle X, AB, CD\rangle \cong C_2^2.$

\begin{lemm}\label{lem7}
$\Theta(x_1)=X^i(AB)^t(CD)^sC$ or $X^i(AB)^kA(CD)^u$ for some integers $i,t,s,k,u.$
\end{lemm}

\begin{proof} Assume  $\Theta(x_1)=X^i(AB)^kA(CD)^sC$ for some integers $i,k,s.$ Since  $\Theta(x_1), \Theta(c_{1,0}c_{1,1})$ and  $\Theta(c_{1,1}c_{1,2})$ generate $\mathscr{G}$ one sees that $\langle[AC],[\Theta(c_{1,0}c_{1,1})], [\Theta(c_{1,1}c_{1,2})]\rangle \cong C_2^2.$ This shows that, without loss of generality, $[\Theta(c_{1,0}c_{1,1})]=[A]$. Thus, we have that $\Theta(c_{1,0}c_{1,1})=(AB)^jA$ for some $j$. We claim that  $\Theta(c_{1,1}c_{1,2})=(AB)^tA$ for some  $t.$ In fact, since $\Theta(c_{1,0})$ and $\Theta(c_{1,2})$ are involutions that are conjugate, one sees that their product has odd order. Similarly, the equality $(c_{1,0}c_{1,1})(c_{1,1}c_{1,2})=c_{1,0}c_{1,2}$ shows that the product of the involutions $\Theta(c_{1,0}c_{1,1})$ and $\Theta(c_{1,1}c_{1,2})$ has odd order as well, and hence they are conjugate, as claimed.
It follows that 
$$\mathscr{G}=\langle X^i(AB)^kA(CD)^sC,(AB)^jA,(AB)^tA\rangle.$$
But this would imply that 
$\D_m\cong\langle(CD)^sC\rangle$, which is a contradiction. Thus $\Theta(x_1)$ is as desired.
\end{proof}

We recall that $\pi_1$ and $\pi_2$ are the canonical projections from $\mathscr{G}$ onto $C_n=\langle X\rangle$ and  $\D_l =\langle A, B \rangle$ respectively, and that $\Theta_i:= \pi_i\circ \Theta$ for $i=1,2.$

\begin{lemm}
$\hat{\alpha}$ is equal to $\lcm(n,l)$ or $\lcm(n,m)$.
\end{lemm}

\begin{proof} By Lemma \ref{lem7},  there are two possibilities for $\theta(x_1).$ We assume the former, namely, 
$\Theta(x_1)=X^i(AB)^t(CD)^sC$ for some integers $i,t,s.$ As $\Theta_1(c_{1,0})=\Theta_1(c_{1,1})=1,$ the equality $\mathscr{G}=\langle \Theta(x_1), \Theta(c_{1,0}), \Theta(c_{1,1})\rangle$ implies that $\langle X^i \rangle \cong C_n$ and therefore the order of $X^i$ is $n.$ Besides,  the equality $\D_l=\langle\Theta_2(x_1),\Theta_2(c_{1,0}), \Theta_2(c_{1,1})\rangle$ holds, where $\Theta_2(c_{1,0}c_{1,1})$ either is the identity or has order two. If $\Theta_2(c_{1,0}c_{1,1})=(AB)^kA$ then, without loss of generality, we have that $\Theta_2(c_{1,0})=(AB)^kA$ and $\Theta_2(c_{1,1})=1.$ By contrast, if $\Theta_2(c_{1,0}c_{1,1})=1$ then $\Theta_2(c_{1,0})=\Theta_2(c_{1,1})=(AB)^kA$. In fact, otherwise, if $\Theta_2(c_{1,0})=\Theta_2(c_{1,1})=1$ then the involutions $c_{1,0}$ and $c_{1,1}$ would be conjugate and therefore their product would be of odd order, which is a contradiction. In any case, $\D_l=\langle (AB)^t,(AB)^kA\rangle$ and therefore the order of $(AB)^t$ is $l.$ All the above guarantees that $\Theta(x_1)=X^i(AB)^t(CD)^sC$ has order $2\lcm(n,l)$ showing that $\hat{\alpha}= \lcm(n,l)$ as desired. Finally, if we assume that $\Theta(x_1)=X^i(AB)^kA(CD)^u$ for some integers $i,k,u$ then --arguing analogously-- we obtain that $\hat{\alpha}=\lcm(n,m)$ and this ends the proof.
\end{proof}

As a result, we have the following proposition. 

\begin{prop}
    If $\mathscr{G}$ acts on $S$ with signature $\sigma_2$ then  the topological genus $g$ of $S$ satisfies 
    \begin{equation*}
        g\geqslant2+4nlm(\tfrac{1}{2}-\tfrac{1}{2N}) \mbox{ where } N=\min\{\lcm(n,l), \lcm(n,m)\}.\end{equation*}
\end{prop}

\subsection*{The signature $\sigma_3=(0;+,[-],\{(\alpha),(-)\})$.} Let $\Lambda_3$ be a NEC group of signature $\sigma_3$ given by 
\begin{equation*}
    \langle e_1,e_2,c_{1,0},c_{1,1},c_{2,0} : c_{1,0}^2= c_{1,1}^2= c_{2,0}^2=(c_{1,0}c_{1,1})^\alpha= e_1^{-1}c_{1,0}e_1c_{1,1}= [e_2, c_{2,0}]= e_1e_2=1\rangle \mbox{ where }\alpha >1.
\end{equation*}The signature of $\Lambda_3^+$ is $(1;\alpha)$ and a presentation for it is $\langle e_1^{-1}, c_{1,0}c_{2,0}, c_{1,0}c_{1,1}\rangle.$ First of all, observe that the relation $[e_1^{-1}, c_{1,0}c_{2,0}]=c_{1,1}c_{1,0}$ implies that $\Lambda_3^+$ is generated by $e_1$ and $c_{1,0}c_{2,0}$ only, and consequently $\Theta(e_1)$ and $\Theta(c_{1,0}c_{2,0})$ must be $\langle X, (AB), (CD)\rangle$-inequivalent elements of $\mathscr{G}$ of even order. Observe, in addition, that $\Theta(c_{1,0}c_{2,0})$ is the product of two involutions of $\mathscr{G}$. Thus, there are six possibilities for $\Theta(e_1, c_{1,0}c_{2,0})$,  listed below. 

\s

{\small
\begin{center}
\setlength{\tabcolsep}{4pt}
\begin{tabular}{lll}
$(X^i(AB)^kA(CD)^u,(AB)^tA(CD)^sC)$ & $(X^i(AB)^kA(CD)^u,(AB)^{k'}(CD)^sC)$ & $(X^i(AB)^t(CD)^sC,(AB)^kA(CD)^{s'})$ \\
$(X^i(AB)^t(CD)^sC,(AB)^kA(CD)^uC)$ & $(X^i(AB)^kA(CD)^sC,(AB)^{k'}A(CD)^u)$ & $(X^i(AB)^kA(CD)^sC,(AB)^t(CD)^{s'}C)$
\end{tabular}
\end{center}
}
\s

\begin{lemm}
    $\alpha=\lcm(l,m)$.
\end{lemm}

\begin{proof}We first assume that $\mathscr{G}=\langle \Theta(e_1)=X^i(AB)^kA(CD)^u,\Theta(c_{1,0}c_{2,0})=(AB)^{k'}(CD)^sC\rangle.
$ By proceeding as in the previous lemmata, we see that the orders of $(AB)^{k'}$ and $(CD)^u$ are $l$ and $m$ respectively. In particular $k'$ and $u$ cannot be zero. The relation $e_1^{-1}c_{1,0}c_{2,0}e_1c_{2,0}c_{1,0}=c_{1,1}c_{1,0}$ shows that $\Theta(c_{1,1}c_{1,0})=(BA)^{2k'}(DC)^{2u}$. Thus, the order $\alpha$ of $\Theta(c_{1,1}c_{1,0})$ 
 is $\lcm(l,m)$, as desired. The remaining cases follow verbatim.
\end{proof}

We then derive the following proposition.

\begin{prop}
    If $\mathscr{G}$ acts on $S$ with signature $\sigma_3$ then the topological genus $g$ of $S$ is \begin{equation*}g=2+4nlm(\tfrac{1}{2}-\tfrac{1}{2N}) \mbox{ where } N=\lcm(l,m).
    \end{equation*}
\end{prop}

\subsection*{The signature $\sigma_4=(0;+,[3],\{(2,2,2)\})$.} Let $\Lambda_4$ be a NEC group of signature $\sigma_4$
 with canonical presentation given by generators $x_1,e_1,c_{1,0},c_{1,1},c_{1,2},c_{1,3}$ and relations
\begin{equation*}
   x_1^3= c_{1,0}^2= c_{1,1}^2= c_{1,2}^2= c_{1,3}^2= (c_{1,0}c_{1,1})^2= (c_{1,1}c_{1,2})^2= (c_{1,2}c_{1,3})^2= e_1^{-1}c_{1,0}e_1c_{1,3}=x_1e_1=1.
\end{equation*}The reduced area of this group is $\tfrac{5}{12}$. The fact that the involutions $\Theta(c_{1,0})$ and $ \Theta(c_{1,3})$ are conjugate coupled with the equalities  $(c_{1,0}c_{1,1})^2= (c_{1,1}c_{1,2})^2= (c_{1,2}c_{1,3})^2=1$ imply that the involutions $\Theta(c_{1,0}), \Theta(c_{1,1})$ and $\Theta(c_{1,2})$ are pairwise non-conjugate. It follows that, without loss of generality, we can assume that \begin{equation*}
    \Theta(x_1,c_{1,0}, c_{1,1}, c_{1,2})=(X^i(AB)^t(CD)^u, (AB)^kA, (CD)^sC, (AB)^{k'}A(CD)^{s}C).
\end{equation*}As argued before, we can see that $X^i$ and $(CD)^u$ have order $n$ and $m$ respectively. This, together with the fact that $x_1^3=1$ shows that $n=m=3$ and therefore $\mathscr{G}=C_3 \times \D_l \times \D_3$. According to Lemma  \ref{existe}, this group acts with signature $(0; +, [2,6], \{(-)\})$ and the reduced area of this latter group is $\tfrac{1}{3}$ which is smaller than the reduced area of $\Lambda_4.$ Thus, this case can be disregarded as, if such an action were realised then the topological genus of the corresponding surface would be greater than the value given in Lemma \ref{existe}.

\subsection*{The remaining signatures} We claim that the remaining signatures are not realised. Let $\Lambda_5$ be a NEC group of signature $\sigma_5$ with presentation
\begin{equation*}
    \langle x_1,x_2,e_1,c_{1,0},c_{1,1} : x_1^2= x_2^3= c_{1,0}^2=c_{1,1}^2= (c_{1,0}c_{1,1})^2= e_1^{-1}c_{1,0}e_1c_{1,1}= x_1x_2e_1=1\rangle.
\end{equation*}As $c_{1,0}$ and $c_{1,1}$ are conjugate, the product of the involutions $\Theta(c_{1,0})$ and $\Theta(c_{1,1})$ must be of odd order, contradicting the relation $(c_{1,0}c_{1,1})^2=1.$ Similarly, let $\Lambda_6$ be a NEC group  of signature $\sigma_6,$ presented as
\begin{equation*}
    \langle x_1, e_1,c_{1,0},c_{1,1} :  x_1^\alpha= c_{1,0}^2=c_{1,1}^2= (c_{1,0}c_{1,1})^\beta= e_1^{-1}c_{1,0}e_1c_{1,1}=x_1e_1=1\rangle.
\end{equation*}The signature of $\Lambda_6^+$ is $(0;\alpha, \alpha, \beta)$ and a canonical presentation for it is  $\langle x_1, c_{1,0}x_1^{-1}c_{1,0}, c_{1,0}c_{1,1}\rangle.$ In particular, $\mathscr{G}$ must be generated by $\Theta(x_1)$ and a conjugate of it, which is impossible. Finally, write 
\begin{equation*}
   \Lambda_7= \langle d_1, e_1, c_{1,0},c_{1,1} : c_{1,0}^2= c_{1,1}^2= (c_{1,0}c_{1,1})^\alpha=e_1^{-1}c_{1,0}e_1c_{1,1}= d_1^2e_1=1\rangle.
\end{equation*}The signature of  $\Lambda_7^+$ is $(1;\alpha)$ and a canonical presentation for it is given by $
\langle c_{1,0}d_1,d_1^{2},c_{1,1}c_{1,0}\rangle.$ In particular, $\mathscr{G}$ is generated by $\Theta(c_{1,0}d_1)$  and $\Theta(d_1^2)$. It follows that $\Theta(d_1^2)$ must have even order, and therefore the order of $\Theta(d_1)$ must be divisible by $4$, which is impossible.

\s

All the above is the proof of  the main theorem for the group $\mathscr{G}=C_n \times \D_l \times \D_m$ where $n, m, l$ are odd integers. We now proceed to study the group $\mathscr{H}.$  From the monotonicity of the symmetric crosscap number, it follows that $$\tilde\sigma(\mathscr{H})\geqslant\tilde\sigma(\mathscr{G})=2+4nlm(\tfrac{1}{2}-\tfrac{1}{2M}) \mbox{ where }M=\min\{\lcm(n,l),\lcm(n,m), \lcm(l,m)\}.$$Thus, the proof of the main theorem for $\mathscr{H}$ follows from the following lemma.

\begin{lemm}
There is an unbordered non-orientable Klein surface of topological genus $$2+4nlm(\tfrac{1}{2}-\tfrac{1}{2M}) \mbox{ where } M=\min\{\lcm(n,l),\lcm(n,m), \lcm(l,m)\},$$ endowed with a group of automorphisms  isomorphic to $\mathscr{H}$.
\end{lemm}

\begin{proof}
Assume $M=\lcm(n,l)$ and let $\Lambda$ be a NEC group of signature $(0;+,[-],\{(2M,2,2,2)\})$ with canonical generators 
$c_{1,0},c_{1,1},c_{1,2},c_{1,3},c_{1,4}$ and relations$$ c_{1,0}^2= c_{1,1}^2= c_{1,2}^2= c_{1,3}^2=c_{1,4}^2=(c_{1,0}c_{1,1})^{2M}= (c_{1,1}c_{1,2})^2= (c_{1,2}c_{1,3})^2= (c_{1,3}c_{1,4})^2=c_{1,0}c_{1,4}=1.$$We claim that the map $\Theta: \Lambda \to \mathscr{H}$ given by
$$\Theta(c_{1,0}, c_{1,1}, c_{1,2}, c_{1,3}, c_{1,4})=((EF)EA,EBD,E,AC,(EF)EA)$$
is a u-ske. Indeed, $\Theta$ is surjective, preserves the order of the finite order elements of $\Lambda,$ and the orientation-reversing element $((c_{1,4}c_{1,2})^nc_{1,3}(c_{1,0}c_{1,1})^M)^m$ belongs to the kernel of $\Theta$. We conclude by  the Riemann-Hurwitz formula. The remaining cases  are analogous.
\end{proof}

The discussion of this section can be summarised as follows. If $n,l,m\geqslant 3$ are odd then $\tilde{\sigma}(C_n \times \D_l\times \D_m)=\tilde{\sigma}(\D_n \times \D_l\times \D_m)=2+4nlm(\tfrac{1}{2}-\tfrac{1}{2M})$ where $M=\min\{\lcm(n,l),\lcm(n,m), \lcm(l,m)\}.$

\section{interlude: Abelian groups and reduced areas}\label{inter}

Let $K$ be a finite non-trivial group. We denote by  $\upsilon(K)$ the smallest reduced area among the reduced areas associated to actions of $K$ on unbordered non-orientable Klein surfaces, namely, $$\upsilon(K)=\min\{\mu(\sigma): K \mbox{ acts on some } X \in \mathscr{M}_{g,0,-} \mbox{ with signature }\sigma\}$$

As anticipated in the introduction, Gromadzki in \cite{GroA} succeeded in determining $\upsilon(K)$ for each non-cyclic abelian group $K$. The following lemma is a direct application of the results in \cite{GroA}.
 
 \begin{lemm}\label{abel} Let $n \geqslant 3$ be an integer. Then $\upsilon(C_2^6)=\frac{3}{4}, \upsilon(C_2^5)=
\upsilon(C_2^2 \times C_n)=\frac{1}{2}$ if $n$ is even, and
\begin{displaymath}\upsilon(C_2^3 \times C_n)=
\left\{ \begin{array}{ll}
\tfrac{1}{2} & \textrm{if $n$ is odd}\\
\tfrac{3}{4} & \textrm{if $n$ is even}
  \end{array} \right. \, \mbox{ and } \, \,\,
\upsilon(C_2^4 \times C_n)=
\left\{ \begin{array}{ll}
\tfrac{3}{4} & \textrm{if $n$ is odd}\\
1 & \textrm{if $n$ is even.}
  \end{array} \right.
\end{displaymath}
\end{lemm}

The following result, that is inspired in the ideas employed in \cite[\S3]{GroA}, shows that the smallest reduced area is somehow decreasing under group epimorphisms. 

\begin{prop}\label{bajando}
Let $G$ and $H$ be finite groups and let $\pi : G \to H$ be a group epimorphism. Assume that $H$ is a non-cyclic abelian group different from  $C_2^3$ and $C_2 \times C_{2k}$ for $k \geqslant 1.$ If $G$ acts on an unbordered non-orientable Klein surface with signature $\sigma$ then $H$ acts on an unbordered non-orientable Klein surface  with signature $\sigma'$ such that $\mu(\sigma')\leqslant \mu(\sigma)$.
\end{prop}

\begin{proof}Assume that $G$ and $H$ are as in the statement of the proposition. Let $$\sigma=(g;\pm,[m_1, \dots, m_r],\{(n_{i0},\dots,n_{is_i})\}_{i=1, \ldots, k}),$$be the signature of the action of $G$ and let $\Lambda$ be a NEC group of signature $\sigma,$ that we assume to be canonically presented. We also assume the action of $G$ to be represented by the u-ske $\Theta: \Lambda \to G.$ Observe that the composite map $\Psi: = \pi \circ \Theta:\Lambda \to H$ is surjective and satisfies $\Psi(\Lambda ^+)=H$. If $\Psi$ is an u-ske then the proposition holds trivially with $\sigma'=\sigma$. So, hereafter we assume that $\Psi$ is not an u-ske and then there is  $\lambda \in \{x_i, c_i,c_{i,j-1}c_{i,j}\} \subset \Lambda$ such that its order is strictly greater than the one of $\Psi(\lambda)$. Our goal is to construct a NEC group $\Lambda'$ and a u-ske  $\Psi':\Lambda' \to H$  in such a way that $\mu(\Lambda')\leqslant \mu(\Lambda)$. 

\s

We denote by $I_i$ the set formed by the involutions $c_{i,j}$ for $j=0, \ldots, s_i$ associated with the $i$-th boundary component of $\Lambda.$  We say that the $i$-th boundary component of $\Lambda$ is {\it forgotten} if $\Psi(c_{i,j})=1$ for all  $j.$ Denote by $k'$ the number of forgotten boundary components. For the sake of simplicity in the notation, we assume that the first $k-k'$ boundary components are not forgotten. For each $i = 1, \ldots, k-k'$ we define $$L_i:=\{c_{i,j} \in I_i : \Psi(c_{i,j}) \mbox{ is an  involution}\}$$and denote by $l_i$ its cardinality. We label the elements of $L_i$ as $\tilde{c}_{i,0}, \dots, \tilde{c}_{i,l_i-1}$ keeping the same order as in $I_i.$ Observe that, as $H$ is abelian, the order of $\Psi(\tilde c_{i,j-1}\tilde c_{i,j})$ is equal to $1$ or $2$. Write $$S_i:=\{\tilde{c}_{i,j} \in L_i-\{\tilde{c}_{i,0}\}: \Psi(\tilde{c}_{i,j-1}\tilde{c}_{i,j}) \mbox{ is an involution}\} \cup \{\tilde{c}_{i,0}\},$$and denote by $s_i'$ the cardinality of $S_i-\{\tilde{c}_{i,0}\}$.  We label the elements of $S_i$ as $\bar{c}_{i,0}, \dots, \bar{c}_{i,s_i'}$, keeping the same order as in $L_i.$ We define $R$ as the set formed by the elliptic generators $x_i$ of $\Lambda$ such that $\Psi(x_i)$ is non-trivial. The cardinality of $R$ is denoted by $r'$ and we label its elements as $\bar{x}_1, \ldots, \bar{x}_{r'}$, keeping the order in the subindices. Similarly, we consider the set $E=\{e_{k-k'+1}, \dots, e_k\}$ of canonical generators of $\Lambda$ associated to the forgotten boundary components. We define $E':=\{e_i \in E: \Psi(e_i) \mbox{ is non-trivial}\},$ and denote its cardinality by $k''$. Clearly, $k''\leqslant k'$. We label the elements of $E'$ as $\bar{x}_{r'+1}, \dots, \bar{x}_{r'+k''}$. We denote by $m_i'$ the order of  $\Psi(\bar{x}_i)$ in $H$, for each $i =1, \dots , r'+k''$.

\s

Let $\Lambda'$ be a group of automorphisms of $\mathds{H}$ of signature \begin{displaymath} \sigma'= (g; \pm, [m_1', \dots, m_{r'+k''}'],\{(2, \stackrel{s_i'+\epsilon_i}{\ldots},2)_{i=1, \ldots, k-k'}\}) \mbox{ where } \epsilon_i=
\left\{ \begin{array}{ll}
0 & \textrm{if $\Psi(\bar c_{i,0})=\Psi(\bar c_{i,s_i'})$}\\
1 & \textrm{if $\Psi(\bar c_{i,0})\not=\Psi(\bar c_{i,s_i'})$ }
  \end{array} \right. 
\end{displaymath}The canonical presentation of $\Lambda'$ is given in terms of the following generators:
\begin{enumerate}
\item elliptic transformations $X_i$ for $i=1, \ldots, r'+k'',$
\item involutions $C_{i,j}$ for $i=1,\ldots ,k-k'$ and $j=0,\ldots ,s_i'+\epsilon_i$,
\item orientation-preserving transformations $E_i$ for $i=1, \ldots, k-k',$ and
\item hyperbolic transformations $A_i, B_i$ for $i=1, \ldots, g$ if the sign of $\sigma'$ is $+$, or
\item glide reflexions $D_i$ for $i=1, \ldots, g$ if the sign of $\sigma'$ is $-.$
\end{enumerate}We define the map $\Psi':\Lambda' \to H$ as follows: $\Psi'(X_i, E_i, A_i, B_i, D_i) = \Psi(\bar{x}_i, e_i, a_i, b_i, d_i)$ with the subindices running as before, $\Psi'(C_{i,j})=\Psi(\bar c_{i,j}) \mbox{ for }i=1, \dots k-k' \mbox{ and } j=0, \dots s_i'$ and 
$\Psi'(C_{i,s_i'+1})=\Psi(\bar{c}_{i,0})$ for each $i\in\{j:\epsilon_j=1\}.$ Note that $\Psi'$ sends the finite order elements $X_i, C_i$ and $C_{i,j-1}C_{i,j}$ of $\Lambda'$ to elements of $H$ of the same order. 

\s

{\it Claim.} $\Psi'((\Lambda')^+)=H.$

\s
The fact that $\Theta(\Lambda^+)=G$ implies that  $\Psi(\Lambda^+)=H$. We define
\begin{displaymath}
  \Gamma=
\left\{ \begin{array}{ll}
\langle \{a_1,\dots, a_g,b_1,\dots, b_g, e_1, \dots, e_{k-k'},\bar x_1,\dots,\bar x_{r'+k''}\},S_1, \dots S_{k-k'}\rangle & \textrm{if the sign of $\Lambda$ is $+$}\\
\langle \{d_1,\dots, d_g, e_1,\dots, e_{k-k'},\bar x_1,\dots,\bar x_{r'+k''}\},S_1, \dots S_{k-k'}\rangle & \textrm{if the sign of $\Lambda$ is $-$}
  \end{array} \right. 
\end{displaymath}

Note that if $h \in \Psi(\Lambda^+)$ then $h=\Psi(\lambda)$ for some  $\lambda \in \Lambda^+$. Thus, one has that $h=\Psi(\gamma)$ where $\gamma \in \Gamma$ is obtained after removing from the expression for $\lambda$ those factors that are sent by $\Psi$ to the identity. It then follows that $\gamma \in \Gamma^+$ and therefore $h\in \Psi(\Gamma^+)$. This shows that $\Psi(\Lambda^+) \leqslant \Psi(\Gamma^+)$. Since
 $\Gamma^+ \leqslant  \Lambda^+$ we conclude that $\Psi(\Gamma^+)=\Psi(\Lambda^+)$. In this way, we have that $\Psi'((\Lambda')^+)=\Psi(\Gamma^+)=\Psi(\Lambda^+)=H,$ as claimed.

\s

The assumption that $H$ is a non-cyclic abelian group different from $C_2^3$ and $C_2 \times C_{2k}$ for $k\geqslant 1$ coupled with the discussion above allow us to apply \cite[Lemma 3.1]{GroA} to guarantee that $\Lambda'$ is a NEC group and that $\Psi':\Lambda' \to H$ is an u-ske. To finish the proof of the proposition, it suffices to verify that $\mu(\Lambda')\leqslant \mu(\Lambda)$.  We recall that the reduced area of a NEC group with signature $\sigma$ is $$\epsilon g-2+\alpha+\tfrac{1}{2} \beta \mbox{ where }\alpha=k+\Sigma_{l=1}^r(1-\tfrac{1}{m_l}) \mbox{ and }\beta=\Sigma_{i=1}^k\Sigma_{j=1}^{s_i}(1-\tfrac{1}{n_{i,j}}).$$
Since the topological genus and orientability character of $\Lambda$ and $\Lambda'$ are the same, we only need to compare the values $\alpha$ and $\beta$ for $\Lambda$ and $\Lambda'$ . We write $\alpha_{\Lambda}, \beta_{\Lambda}$ and $\alpha_{\Lambda'}, \beta_{\Lambda'}$ accordingly.

\s

Consider a boundary component of $\Lambda$ that is not forgotten. The period-cycle $(n_{i,1},\dots,n_{i,s_i})$ of $\Lambda$ contributes  $Q=\sum_{j=1}^{s_i}(1-\frac{1}{n_{i,j}})$ to $\beta_{\Lambda}$, whereas the corresponding period-cycle $(2, \stackrel{s_i'+\epsilon_i}{\ldots}, 2)$ of $\Lambda'$ contributes  $Q'=\frac{1}{2}(s_i'+\epsilon_i)$ to $\beta_{\Lambda'}.$ Since $n_{i,j}\geqslant 2$ we have that $Q\geqslant \frac{s_i}{2}$. If 
$\epsilon_i=0$ then $s_i' < s_i$ and $Q' <Q$. On the other hand, if $\epsilon_i=1$ then it follows from the definition of $\epsilon_i$  that $s_i'+1\leqslant s_i$ and consequently $Q'\leqslant Q$ as well. Secondly, we consider 
a boundary component that is forgotten. In this case, $\Lambda'$ has one fewer boundary component  than $\Lambda$, giving rise to a reduction of 1 in $\alpha_{\Lambda'}$ compared with $\alpha_{\Lambda}.$ At the same time, this may produce a new proper period in $\Lambda',$ which contributes  $1-\frac{1}{m_j'}$ to $\alpha_{\Lambda'}.$ Combining these two effects yields a net reduction of at least $\frac{1}{m_j'}$ in $\alpha_{\Lambda'}$  with respect to $\alpha_{\Lambda}.$ Finally, we consider the elliptic generators: each one of them contributes  $1-\frac{1}{m_i}$ to $\alpha_{\Lambda}.$ There are two cases. If $\Psi(x_i)=1$ then there is a reduction of $1-\frac{1}{m_i}$ in $\alpha_{\Lambda'}$ compared with $\alpha_{\Lambda'}$. If $\Psi(x_i)\not=1$ then there is a proper period $X_i \in \Lambda'$ contributing $1-\frac{1}{m_i'}$ to $\alpha_{\Lambda'}$. The fact that $m_i'\leqslant m_i$ shows a resulting reduction of $\frac{1}{m_i}-\frac{1}{m_i'}$ in $\alpha_{\Lambda'}$ with respect to $\alpha_{\Lambda}$. All the above shows that $\mu(\Lambda') \leqslant \mu(\Lambda)$ as desired, and this ends the proof.
    \end{proof}

\section{The case of at least one even parameter}\label{seven}

In this section, we compute the \scc of the groups $\mathscr{G}$ and $\mathscr{H}$ when at least one of the parameters $n,m,l$ is even.

\subsection*{Case 1. We assume that precisely one among the parameters $n,l,m$ is even}

\begin{lemm}
    There is an unbordered non-orientable Klein surface of topological genus $2+2nlm$ endowed with a group of automorphisms isomorphic to $\mathscr{G}$.
\end{lemm}

\begin{proof}
    Let $\Lambda$ be a NEC group of signature $(0;+,[-],\{(2,2),(-)\})$ presented in terms of generators $e_1, e_2, c_{1,0}, c_{1,1},$ $c_{1,2},$ $c_{2,0}$ and relations$$c_{1,0}^2=c_{1,1}^2= c_{1,2}^2= c_{2,0}^2= (c_{1,0}c_{1,1})^2=(c_{1,1}c_{1,2})^2= e_1^{-1}c_{1,0}e_1c_{1,2}= [e_2, c_{2,0}]= e_1e_2=1.$$Consider the map $\Theta : \Lambda \to \mathscr{G}$ given by
$$\Theta(e_1, e_2,c_{1,0},c_{1,1}, c_{1,2}, c_{2,0})=(XAC,X^{-1}AC, B, D,(AB)A, AC).$$ It is clear that $X, B, D \in \Theta(\Gamma).$ To see that $\Theta$ is surjective, it suffices to note that if $m$ is odd then  $A=\Theta((c_{2,0}c_{1,1})^m)$  and $C=\Theta((c_{2,0}c_{1,1})^mc_{2,0})$, whereas if $
 l$ is odd then   $C=\Theta((c_{2,0}c_{1,0})^l)$ and $A=\Theta((c_{2,0}c_{1,0})^lc_{2,0})$. Besides, to see that $\Gamma=\mbox{ker}(\Theta)$ contains orientation-reversing elements it is enough to consider that $e_1^nc_{2,0}$ when $n$ is odd, and $(c_{2,0}c_{1,1})^m(c_{2,0}c_{1,0})^lc_{2,0}$  if $n$ is even. Moreover, it is easy to verify that $\Theta$ maps finite order elements of $\Lambda$ to elements of $\mathscr{G}$ of the same order. All the above shows that the desired Klein surface is $X=\mathds H/\Gamma$, whose genus equals $2+2nlm$ by the Riemann-Hurwitz formula.  
\end{proof}

The lemma above says that $\tilde\sigma(\mathscr{G})\leqslant 2+2nlm.$ Now, the analysis splits naturally into the cases $n=2$ and $n \neq 2.$ We start by considering the latter case.  
   
    \begin{lemm}
        If $n\neq 2$ then there is no action of $\mathscr{G}$ on unbordered non-orientable Klein surfaces of topological genus smaller than $2+2nlm$.
    \end{lemm}

    \begin{proof}
       We proceed by contradiction and assume that such an action of $\mathscr{G}$ exists. Let $\Theta: \Lambda \to \mathscr{G}$ be an u-ske representing the action. The assumption on the topological genus is equivalent to assuming that the reduced area of $\Lambda$ satisfies $\mu(\Lambda) < \tfrac{1}{2}$. Assume that either $l$ or $m$ is even. Then, after composing $\Theta$ with the quotient map induced by the subgroup $\langle (AB)^2, (CD)^2\rangle$ of $\mathscr{G},$ we obtain a group epimorphism $\mathscr{G}\to C_2^3 \times C_n$ where $n$ is odd. The group $C_2^3 \times C_n$ satisfies the hypothesis of Proposition \ref{bajando} and consequently  acts on an unbordered non-orientable Klein surface with  signature $\sigma_1$ such that $\mu(\Lambda_1)\leqslant  \mu(\Lambda)$  where $\Lambda_1$ is a NEC group of signature $\sigma_1$. However, according to Lemma \ref{abel}, we have that $\upsilon(C_2^3 \times C_n)=\tfrac{1}{2}$. By definition, we have that  $\upsilon(C_2^3 \times C_n)\leqslant  \mu(\Lambda_1)$ and consequently 
$\tfrac{1}{2}=\upsilon(C_2^3 \times C_n)\leqslant \mu(\Lambda_1)\leqslant \mu(\Lambda) < \tfrac{1}{2}$, which is a contradiction. We proceed analogously when 
$n$ is even, but splitting into cases according to its residue class modulo $4.$
If $n \equiv 2 \mbox{ mod }4$ then there is a group epimorphism $\mathscr{G}\to C_2^3 \times C_{\frac{n}{2}}$ and if $n \equiv 0 \mbox{ mod }4$ then  there is a group epimorphism $\mathscr{G}\to C_2^2\times C_n.$ The proof follows after noticing that, as in the previous case, the groups $C_2^3 \times C_{\frac{n}{2}}$ and $C_2^2\times C_n$ satisfy the hypothesis of Proposition \ref{bajando} and $\upsilon(C_2^3 \times C_{\frac{n}{2}})=\upsilon(C_2^2\times C_n)=\tfrac{1}{2}$.
\end{proof}

From the lemmata above follows that $\tilde{\sigma}(\mathscr{G})=2+2nlm$ for $n \neq 2.$ By the monotonicity, we have that if $n \neq 2$ then  $\tilde{\sigma}(\mathscr{H}) \geqslant 2+2nlm.$  The following lemma shows that the inequality above is an equality for $n \neq 2.$

\begin{lemm}
There is an unbordered non-orientable Klein surface of topological genus $2+2nlm$ endowed with a group of automorphisms isomorphic to $\mathscr{H}$.
\end{lemm}
\begin{proof}
Let $\Lambda$ be a NEC group of signature $(0;+,[-], \{(2^5)\})$ with canonical presentation in terms of generators $c_{1,0},c_{1,1}, c_{1,2}, c_{1,3}, c_{1,4}, c_{1,5}$ and relations $$ c_{1,0}^2=c_{1,1}^2= c_{1,2}^2=c_{1,3}^2= c_{1,4}^2= c_{1,5}^2= (c_{1,0}c_{1,1})^2= (c_{1,1}c_{1,2})^2= (c_{1,2}c_{1,3})^2=(c_{1,3}c_{1,4})^2= (c_{1,4}c_{1,5})^2=c_{1,0}c_{1,5}=1.$$Without loss of generality, we can assume $n$ even as the remaining cases are analogous. A  computation similar to the ones done in the previous lemmata shows that the map $$\Theta:\Lambda \to \mathscr{H} \, \mbox{ given by } \, \Theta(c_{1,0}, c_{1,1}, c_{1,2}, c_{1,3}, c_{1,4}, c_{1,5})=(EA,EC,B,F,AD,EA)$$is a u-ske. Thus, the desired surface is $X=\mathds{H}/\mbox{ker}(\Theta)$ as its genus is $2+2nlm.$
\end{proof}

Finally, we address the case $n=2.$   As $m$ and $l$ are odd,  we have that $\mathscr{G} \cong \D_{2l}\times \D_m \cong \D_{l}\times \D_{2m}$ and $\mathscr{H} \cong \D_{2l} \times \D_{2m}.$ Without loss of generality we can assume $l  \geqslant m.$ The \scc of the direct product of two dihedral groups was partially determined in \cite{EM1} and completed more recently in \cite{EMC}. Indeed, according to \cite[Theorem 2.1]{EMC}, we have that $\tilde{\sigma}(\mathscr{G})=2+2l(m-1)$ and $\tilde{\sigma}(\mathscr{H})=2+4lm.$

\s

  Summing up, if only one among the parameters $n,l,m$ is even, then $$\tilde{\sigma}(\D_n \times \D_l \times \D_m)=2+2nlm \, \mbox{ and } \, \tilde{\sigma}(C_n \times \D_l \times \D_m)=  \left\{ \begin{array}{ll}
 2+2nlm & \textrm{if $n \neq 2$}\\
 2+2l(m-1) & \textrm{if $n=2, \, l \geqslant m$}
  \end{array} \right.
 $$   
 
\subsection*{Case 2. We assume that precisely two among the parameters $n,l,m$ are even}

\begin{lemm}
    There is an unbordered non-orientable Klein surface of topological genus $2+3nlm$ endowed with a group of automorphisms isomorphic $
    \mathscr{G}$.
\end{lemm}

\begin{proof}
        Let $\Lambda$ be a NEC group of signature  $(0;+,[-],\{(2,2,2),(-)\})$ with canonical presentation given in terms of generators $e_1,e_2,c_{1,0},c_{1,1},c_{1,2},c_{1,3},c_{2,0}$ and relations
   $$c_{1,0}^2= c_{1,1}^2=c_{1,2}^2= c_{1,3}^2= c_{2,0}^2=(c_{1,0}c_{1,1})^2= (c_{1,1}c_{1,2})^2= (c_{1,2}c_{1,3})^2= e_1^{-1}c_{1,0}e_1c_{1,3}= [e_2,c_{2,0}]=e_1e_2=1.$$

Assume first that $l$ and $m$ are even, and consider the map  $\Theta:\Lambda \to \mathscr{G}$ given by
$$
\Theta(e_1, e_2, c_{1,0}, c_{1,1}, c_{1,2}, c_{1,3},  c_{2,0})=(X(CD),X^{-1}(DC),B,BC,C,B,A).$$Observe that $X=\Theta((c_{1,2}e_1)^{n+1})$ and  $D=\Theta((c_{1,2}e_1)^n)$ and therefore $\Theta$ is surjective. Moreover $c_{1,0}c_{1,1}c_{1,2}$ belongs to the kernel of $\Theta$ and reverses the orientation. Thus, as $\Theta$ sends finite order elements to elements of $\mathscr{G}$ of the same order, we conclude that $X =\mathds H/\mbox{ker}(\Theta)$ is the desired surface. The topological genus of $X$ is $2+3nlm$ by the Riemann-Hurwitz. Assume now that $n$ is even. Without loss of generality we can also assume that $l$ is even.  The map $\Theta:\Lambda\to \mathscr{G}$ given by
    \begin{align*}
        \Theta(e_1, e_2, c_{1,0},c_{1,1}, c_{1,2}, c_{1,3}, c_{2,0})=(X,X^{-1},BC,B,C,BC,AD)
    \end{align*}is an u-ske. The element $c_{1,0}c_{1,1}c_{1,2}$ belongs to the kernel of $\Theta$ and reverses the orientation, and we conclude as in the previous case. 
 \end{proof}

\begin{lemm}\label{l16}
If $n\neq 2$ then there is no action of $\mathscr{G}$ on unbordered non-orientable Klein surfaces of topological genus smaller than $2+3nlm$.
\end{lemm}

\begin{proof}
       If such an action exists then there is a NEC group $\Lambda$ of reduced area smaller than $\frac{3}{4}$ and an u-ske $\Theta: \Lambda \to \mathscr{G}$ representing the action. By proceeding as in the previous lemmata, we see that if $n$ is odd  then there is a group epimorphism $\mathscr{G}\to C_2^4\times C_n$, and if $n$ is even then there is a group epimorphism $\mathscr{G}\to C_2^3\times C_n$. By Lemma \ref{abel}, the proof follows after noticing that $\upsilon(C_2^4\times C_n)=\upsilon(C_2^3\times C_n)=\tfrac{3}{4}$ for each $n \neq 2$ with the parity as before.
\end{proof}

All the above says that if $n \neq 2$ then $\tilde{\sigma}(\mathscr{G})=2+3nlm.$ Now, we consider the case of $\mathscr{H}.$
\begin{lemm}
There is an unbordered non-orientable Klein surface of topological genus $2+4nlm$ endowed with a group of automorphisms isomorphic to $\mathscr{H}$.
\end{lemm}
\begin{proof} Without loss of generality, we can assume $n$ to be odd. The proof follows after considering the u-ske $\Theta: \Lambda \to \mathscr{H}$ given by $$\Theta(c_{1,0},c_{1,1}, c_{1,2}, c_{1,3}, c_{1,4}, c_{1,5}, c_{1,6})=(A,EA,E,DE,B,FC,A)$$ where $\Lambda$ is a NEC group of signature $(0;+,[-], \{(2^6)\})$ canonically presented.
\end{proof}

\begin{lemm}
There is no action of $\mathscr{H}$ on unbordered non-orientable Klein surfaces of topological genus smaller than $2+4nlm$.
\end{lemm}

\begin{proof} The proof is analogous to the one of Lemma \ref{l16}. Indeed, the result follows  after noticing that if such an action exists then there is a group epimorphism $\mathscr{H} \to C_2^5$ coupled with the fact that $\upsilon(C_2^5)=\tfrac{1}{2}.$   
\end{proof}

As in the previous case,  the behavior for $n=2$ is slightly different for $\mathscr{G}$. In fact, in such case $m$ or $l$ is odd and therefore $\mathscr{G}$ is isomorphic to $\D_l \times \D_{2m}$ or $\D_{2l} \times \D_m$ respectively. In any case, according to \cite[Proposition 9]{EM1}, it holds that $\tilde{\sigma}(\mathscr{H})=2+2lm.$ 

\s

 Summing up: if precisely two among the parameters $n, l, m$ are even, then $$\tilde{\sigma}(\D_n \times \D_l \times \D_m)=2+4nlm \, \mbox{ and } \, \tilde{\sigma}(C_n \times \D_l \times \D_m)=  \left\{ \begin{array}{ll}
 2+3nlm & \textrm{if $n \neq 2$}\\
 2+2lm & \textrm{if $n=2.$}
  \end{array} \right.$$

 \subsection*{Case 3. We assume that the parameters $n,l,m$ are even} 

As the lemmata and proofs are analogous to the previous case, we only give an outline of the proof.

\begin{lemm}All the surfaces are unbordered non-orientable Klein surfaces.
\begin{enumerate}
\item There is a surface of topological genus $2+4nlm$  with a group of automorphisms isomorphic to $\mathscr{G}$.
\item If $n \neq 2$ then there is no action of $\mathscr{G}$ on   surfaces of topological genus smaller than $2+4nlm$.
 \item There is a  surface of topological genus $2+6nlm$  with a group of automorphisms isomorphic to $\mathscr{H}$.
\item There is no action of $\mathscr{H}$ on surfaces of topological genus smaller than $2+6nlm$.
\item There is a surface of topological genus $2+4lm$  with a group of automorphisms isomorphic to $C_2 \times \D_l \times \D_m$.
\item There is no action of $C_2 \times \D_l \times \D_m$ on         surfaces of topological genus smaller than $2+4lm$.
\end{enumerate}
\end{lemm}

\begin{proof}\mbox{}
\begin{enumerate}
\item It suffices to consider the following u-ske, where $\Lambda$ is a NEC group of signature  $(0;+,[-],\{(2^4),(-)\}).$ $$\Theta(e_1, e_2,c_{1,0}, c_{1,1}, c_{1,2}, c_{1,3}, c_{1,4}, c_{2,0})=(X,X^{-1},D,A,C,B,D,AD).$$  
\item If such an action exists then there is a group epimorphism $\mathscr{G} \to C_2^4 \times C_n$ and this contradicts the equality $\upsilon(C_2^4 \times C_n)=1$ for all $n$ even different from $2.$
\item It suffices to consider a NEC group of signature $(0;+,[-], \{(2^7)\})$ and the u-ske $$\Theta(c_{1,0},c_{1,1},c_{1,2}, c_{1,3}, c_{1,4}, c_{1,5}, c_{1,6}, c_{1,7})=(E, A, C, B, F, D, ED, E).$$
\item If such an action exists then there is an epimorphism $\mathscr{G}\to C_2^6$ contradicting $\upsilon(C_2^6)=\frac{3}{4}.$
\item It suffices to consider a NEC group of signature $(0;+,[-],\{(2^6)\})$ and the u-ske $$\Theta(c_{1,0},c_{1,1},c_{1,2}, c_{1,3}, c_{1,4}, c_{1,5}, c_{1,6})=(X, A, C, B, D, AD, X).$$
\item If such an action exists then there is an  epimorphism $\mathscr{G}\to C_2^5$ contradicting $\upsilon(C_2^5)=\tfrac{1}{2}.$
\end{enumerate}
\end{proof}
Summing up: if the parameters $n, l, m$ are even, then $$\tilde{\sigma}(\D_n \times \D_l \times \D_m)= 2+6nlm \, \mbox{ and } \, \tilde{\sigma}(C_n \times \D_l \times \D_m)=  \left\{ \begin{array}{ll} 2+4nlm & \textrm{if $n \neq 2$}\\
2+4lm & \textrm{if $n=2.$}
\end{array} \right.$$

{}

\begingroup
\begin{thebibliography}{99}

\bibitem{AG}
{\sc N. L. Alling and N. Greenleaf},
{\em Foundations of the Theory of Klein Surfaces}, Lecture Notes in Math., vol. {\bf 219}, Springer-Verlag, Berlin-New York, 1971.

\bibitem{Ba63}
{\sc A. Bacelo},
{\em Symmetric crosscap number of groups of order less than or equal to $63$}, 
J. Aust. Math. Soc. {\bf 103} (2016), 145--156.

\bibitem{Ba17}
{\sc A. Bacelo},
{\em Groups of symmetric crosscap number less than or equal to $17$}, 
Ars Math. Contemp. {\bf 15} (2018), no. 1, 173--190.

\bibitem{Ba1}
{\sc A. Bacelo},
{\em The full group of automorphisms of non-orientable unbordered Klein surfaces of topological genus $6$}, 
Rev. R. Acad. Cienc. Exactas F\'is. Nat. Ser. A Mat. RACSAM {\bf 112} (2018), no. 2, 391--405.

\bibitem{Ba2}
{\sc A. Bacelo},
{\em The full group of automorphisms of non-orientable unbordered Klein surfaces of topological genus $7$}, 
Rev. Mat. Complut. {\bf 31} (2018), no. 1, 247--261.

\bibitem{Ba3}
{\sc A. Bacelo},
{\em The full group of automorphisms of non-orientable unbordered Klein surfaces of topological genus $8$}, 
Comm. Algebra {\bf 52} (2024), no. 11, 4698--4715.

\bibitem{EMC}
{\sc A. Bacelo, J. J. Etayo and E. Mart\'inez}, 
{\em Comparing the real genus and the symmetric crosscap number of a group}, 
Cubo {\bf 27} (2025), no. 3, 659--679.

\bibitem{B83c}
{\sc E. Bujalance},
{\em Cyclic groups of automorphisms of compact nonorientable Klein surfaces without boundary}, 
Pacific J. Math. {\bf 109} (1983), 279--289.

\bibitem{notaemilio}
{\sc E. Bujalance},
{\em A note on the group of automorphisms of a compact Klein surface}, 
Rev. Real Acad. Cienc. Exact. F\'is. Natur. Madrid {\bf 81} (1987), no. 3, 565--569.

\bibitem{BuCi21}
{\sc E. Bujalance and F. J. Cirre},
{\em On the existence of groups of automorphisms of compact Riemann and Klein surfaces}, 
Contemp. Math. {\bf 766} (2021), 71--82.

\bibitem{Blibro}
{\sc E. Bujalance, J. J. Etayo, J. M. Gamboa and G. Gromadzki},
{\em Automorphism Groups of Compact Bordered Klein Surfaces}, Lecture Notes in Math., vol. {\bf 1439}, Springer-Verlag, Berlin, 1990.

\bibitem{B345}
{\sc E. Bujalance, J. J. Etayo and E. Mart\'inez},
{\em The full group of automorphisms of non-orientable unbordered Klein surfaces of topological genus $3, 4$ and $5$}, 
Rev. Mat. Complut. {\bf 27} (2014), 305--326.

\bibitem{conderpage} 
{\sc M. Conder}, 
{\em Personal webpage}, \url{https://www.math.auckland.ac.nz/~conder/}.

\bibitem{EM2}
{\sc J. J. Etayo and E. Mart\'inez},
{\em The symmetric cross-cap number of the group $C_m \times D_n$}, 
Proc. Roy. Soc. Edinburgh Sect. A {\bf 138} (2008), 1197--1213.

\bibitem{EM1}
{\sc J. J. Etayo and E. Mart\'inez},
{\em The action of the groups $D_m \times D_n$ on unbordered Klein surfaces},
Rev. R. Acad. Cienc. Exactas F\'is. Nat. Ser. A Mat. RACSAM {\bf 105} (2011), 97--108.

\bibitem{EE12}
{\sc J. J. Etayo and E. Mart\'inez},
{\em The symmetric crosscap number of the families of groups $DC_3\times C_n$ and $A_4 \times C_n$},
Houston J. Math. {\bf 38} (2012), 345--358.

\bibitem{EE13}
{\sc J. J. Etayo and E. Mart\'inez},
{\em The symmetric crosscap number of the groups of small order}, 
J. Algebra Appl. {\bf 12} (2013), 1250164.

\bibitem{Gre}
{\sc L. Greenberg},
{\em Maximal groups and signatures}, in: Discontinuous Groups and Riemann Surfaces (Proc. Conf., Univ. Maryland, College Park, Md., 1973), Ann. of Math. Stud., no. 79, Princeton Univ. Press, Princeton, NJ, 1974, 207--226.

\bibitem{GroA}
{\sc G. Gromadzki},
{\em Abelian groups of automorphisms of compact nonorientable Klein surfaces without boundary}, 
Comment. Math. Prace Mat. {\bf 28} (1989), 197--217.

\bibitem{QH}
{\sc R. A. Hidalgo, Y. Mar\'in Montilla and S. Quispe},
{\em Generalized quasi-dihedral group as automorphism group of Riemann surfaces}, 
Transform. Groups {\bf 31} (2026), no. 1, 705--736.

\bibitem{QH2}
{\sc R. A. Hidalgo, Y. Mar\'in Montilla and S. Quispe},
{\em Quasi-abelian group as automorphism group of Riemann surfaces}, 
Manuscripta Math. {\bf 175} (2024), no. 1-2, 591--616.

\bibitem{McB67}
{\sc A. M. Macbeath},
{\em The classification of non-euclidean crystallographic groups}, 
Canad. J. Math. {\bf 19} (1967), 1192--1205.

\bibitem{May75}
{\sc C. L. May},
{\em Automorphisms of compact Klein surfaces with boundary}, 
Pacific J. Math. {\bf 59} (1975), no. 1, 199--210.

\bibitem{May77}
{\sc C. L. May},
{\em Large automorphism groups of compact Klein surfaces with boundary. I}, 
Glasg. Math. J. {\bf 18} (1977), no. 1, 1--10.

\bibitem{May01}
{\sc C. L. May},
{\em The symmetric crosscap number of a group}, 
Glasg. Math. J. {\bf 43} (2001), no. 3, 399--410.

\bibitem{N90}
{\sc S. M. Natanzon},
{\em Klein surfaces}, 
 Math. Surveys {\bf 45} (1990), no. 6, 53--108.

\bibitem{uni}
{\sc R. Preston},
{\em Projective structures and fundamental domains on compact Klein surfaces}, 
Ph.D. Thesis, Univ. Texas at Austin (1975).

\bibitem{singerman71g}
{\sc D. Singerman},
{\em Automorphisms of compact non-orientable Riemann surfaces}, 
Glasg. Math. J. {\bf 12} (1971), 50--59.

\bibitem{singerman74}
{\sc D. Singerman},
{\em On the structure of non-Euclidean crystallographic groups}, 
Proc. Cambridge Philos. Soc. {\bf 76} (1974), 233--240.

\bibitem{Tucker} 
{\sc T. W. Tucker},
{\em Symmetric embeddings of Cayley graphs in non-orientable surfaces}, 
in: Graph Theory, Combinatorics, and Applications, Vol. 2 (Kalamazoo, MI, 1988), Y. Alavi et al. (eds.), Wiley-Intersci. Publ., John Wiley \& Sons, New York, 1991, 1105--1120.
\end{thebibliography}
\endgroup
\end{document}